\documentclass[11pt,leqno,letterpaper]{amsart}
\usepackage[letterpaper,left=1.22in,right=1.22in,top=1.08in,bottom=1.04in,
  headheight=14pt,headsep=17pt]{geometry}
\usepackage{lmodern,amsmath,amssymb,amsthm,microtype}
\usepackage{tikz}
\usetikzlibrary{arrows.meta}
\usepackage[hidelinks,bookmarksopen=true,pdfauthor={Ciprian Demeter},
  pdftitle={Dimension one is exceptional for the periodic Schr\"odinger maximal function}]{hyperref}

\newtheorem{theorem}{Theorem}[section]
\newtheorem{lemma}[theorem]{Lemma}
\newtheorem{proposition}[theorem]{Proposition}
\theoremstyle{remark}
\newtheorem{remark}[theorem]{Remark}
\theoremstyle{plain}
\newtheorem{conjecture}[theorem]{Conjecture}
\numberwithin{equation}{section}

\newcommand{\T}{\mathbb T}
\newcommand{\Z}{\mathbb Z}
\newcommand{\cA}{\mathcal A}
\newcommand{\cN}{\mathcal N}
\newcommand{\cP}{\mathcal P}
\newcommand{\cD}{\mathcal D}
\newcommand{\vp}{\mathbf p}
\newcommand{\vm}{\mathbf m}
\newcommand{\vu}{\mathbf u}
\newcommand{\vk}{\mathbf k}
\newcommand{\laa}{\mathrel{\lessapprox}}
\newcommand{\gaa}{\mathrel{\gtrapprox}}
\newcommand{\norm}[1]{\left\|#1\right\|}
\newcommand{\bsq}{\mathrel{\blacksquare}}
\DeclareMathOperator{\lcm}{lcm}

\title[Dimension one and the periodic Schr\"odinger maximal function]
{Dimension one is exceptional for the\\
periodic Schr\"odinger maximal function}
\author{Ciprian Demeter}
\address{Department of Mathematics, Indiana University,
831 East 3rd St., Bloomington, IN 47405}
\email{demeterc@iu.edu}
\thanks{The author is partially supported by NSF grant DMS-2349828.}
\date{}

\begin{document}

\begin{abstract}
We identify a striking phenomenon in the hierarchy of periodic
Schr\"odinger operators.
It has been recently proved that for $d\ge2$ the exponent $d/(d+2)$ in
the periodic Schr\"odinger maximal estimate is sharp throughout the
range $1\le p\le 2(d+2)/d$. We prove
that in dimension one the corresponding exponent $1/3$ can be improved
as soon as $p<6$.

Our argument refines the method introduced in~\cite{D}.
In particular, we flesh out the suggestion we made there to pass from pairs
to triples of vertices when counting joint neighbors.
The new insight is that we can afford to be rather particular
about the arithmetic properties of our three vertices, since the very
obstruction to finding such a triple allows us to count the edges by
elementary Fourier analysis.
\end{abstract}

\maketitle

\section{Introduction}

Let $\T=\mathbb R/\Z$, $e(x)=e^{2\pi ix}$ and write
\[
 \mathcal M a(x)=\sup_{t\in\T}\left|\sum_{n=1}^N a_ne(nx+n^2t)\right|.
\]
As in~\cite{D}, we write $A\laa B$ if $A\lesssim_\epsilon N^\epsilon B$
for each $\epsilon>0$.

\begin{theorem}\label{maximal}
Assume $\sum_{n=1}^N|a_n|^2=1$. For $N^{9/28}\le\lambda\le N^{1/2}$ we have
\begin{equation}\label{level}
 |\{x\in\T:\mathcal M a(x)\ge\lambda\}|\laa\frac{N}{\lambda^4}.
\end{equation}
We also break the $1/3$-barrier in the global $L^4$ estimate
\begin{equation}\label{normfour}
 \|\mathcal M a\|_{L^4(\T)}\laa N^{5/16}.
\end{equation}
\end{theorem}

We proved~\eqref{level} in~\cite{D} for $\lambda\gaa N^{7/20}$ and
conjectured it for $\lambda\ge N^{1/4}$. In Section~4 of~\cite{D} we
already recovered the exponent $1/3$ of Moyua and Vega~\cite{MV} in
$L^6$, hence also in $L^4$. Let us explain the significance of the gain
over $1/3$.

For $d\ge1$ let
\[
 A_{p,d}(N)=\sup_{\|a\|_{\ell^2}=1}
 \left\|\sup_{t\in\T}\left|
 \sum_{n\in[-N,N]^d\cap\Z^d}a_ne(n\cdot x+|n|^2t)
 \right|\right\|_{L^p(\T^d)}.
\]
Write $p_d=2(d+2)/d$. By Bernstein's inequality in $t$ and the
discrete restriction estimate for the paraboloid~\cite{B,BD} we have
\begin{equation}\label{critical}
 A_{p_d,d}(N)\laa N^{2/p_d}=N^{d/(d+2)}.
\end{equation}
See also the proof of~\cite[Proposition~3.1]{CLS}. This is sharp, as can be seen by
taking all coefficients equal, $t=0$ and $|x|\le c_d/N$.

\begin{samepage}
What do we gain by decreasing $p_d$ in~\eqref{critical}? The recent
counterexamples of Fenves and~Tan~\cite{FT} and, independently, Cen,
Gao and Zhang~\cite{CGZ} show that for $d\ge2$ we gain nothing even if
we go all the way down to $p=1$. Indeed, the maximal function can be
$\gtrsim N^{d/(d+2)}$ on a set of measure $\gtrsim1$.

\end{samepage}

Thus for $d\ge2$ the optimal power of $N$ is now known for all $p$. We have
\[
 A_{p,d}(N)\laa N^{\alpha_d(p)},\qquad
 \alpha_d(p)=
 \begin{cases}
 \dfrac{d}{d+2},&1\le p\le p_d,\\[6pt]
 \dfrac d2-\dfrac dp,&p_d<p\le\infty.
 \end{cases}
\]
For $p>p_d$ the example with $t=0$ gives the lower bound. Bernstein's
inequality in $t$ and~\cite[Theorem~2.4 and Remark~2.5]{BD} give the
upper bound with no $N^\epsilon$ loss.

For $d=1$ we gain a power of $N$ no matter how little we decrease
$p_1=6$. Indeed, applying~\eqref{normfour} separately to the positive and
negative frequencies gives $A_{4,1}(N)\laa N^{5/16}$. We use H\"older's
inequality for $p<4$ and interpolate with~\eqref{critical} for $4<p<6$.

We are unaware of another example in the restriction theory of the
paraboloid where dimension one is exceptional in this sense.

Note also that~\eqref{level} disproves Statement~4.1 in~\cite{FT}.
The set of $\sim N^{2/3}$ frequencies sought there would give, upon
normalizing the coefficients, a maximal function $\gtrsim N^{1/3}$ on
a set of measure $\gtrsim1$. Applying~\eqref{level} separately to the
positive and negative frequencies we see that this measure is $\laa N^{-1/3}$.

\subsection{The reduction to a counting problem}
Write $\lambda=MN^{1/4}$. As in Section~2 of~\cite{D}, a $TT^*$ argument
leads us to the following variant of Conjecture~2.4 in that paper.

\begin{conjecture}\label{counting}
Assume that $1\le M\le N^{1/4}$ and that $Q,2^l$ are dyadic with
$1\le Q\le N$ and $1\le 2^l\lesssim N/Q$. Let
$z_r=(x_r,t_r)\in[0,1]^2$, $1\le r\le R$, with the $x_r$ $1/N$-separated.
Assume that
\begin{equation}\label{hyp}
 R^2\laa \frac{2^{l/2}}{M^2}
 \sum_{r,r'=1}^R\widetilde{1}_{S_{Q,l}}(z_r-z_{r'}).
\end{equation}
Then
\begin{equation}\label{goal}
 R\laa \frac{N}{M^4}.
\end{equation}
\end{conjecture}

Let $\cA(q)=\{0\le a<q:(a,q)=1\}$. For $U\ge1$ put
\[
 S_{Q,l}(U)=
 \bigcup_{q\sim Q}\ \bigcup_{a\in\cA(q)}\ \bigcup_{0\le b<q}
 \left[\frac bq-\frac{U}{2^lq},\frac bq+\frac{U}{2^lq}\right]
 \times
 \left[\frac aq-\frac{1}{2^lqN},\frac aq+\frac{1}{2^lqN}\right].
\]
The indices $q,a,b$ are integers.
Here $q\sim Q$ stands for $Q\le q<2Q$. For $S\subset\mathbb R^2$ we let
$\widetilde{1}_S=1_{S+\Z^2}$. As at the end of Section~2 of~\cite{D},
we write $S_{Q,l}=S_{Q,l}(1)$. In the application we take $U=N^\epsilon$.

We use $\sim$ for two-sided inequalities with $\lesssim$ and write
$\|x\|=\operatorname{dist}(x,\Z)$.

\begin{theorem}\label{main}
Conjecture~\ref{counting} holds in the range
\[
 N^{1/14}\le M\le N^{1/4}.
\]
More generally, if \eqref{hyp} holds with $S_{Q,l}(U)$ in place of $S_{Q,l}$,
where $1\le M\le N^{1/4}$ and $1\le U\le N^{1/14}$, then
\begin{equation}\label{width}
 R\laa \frac{UN}{M^4}+\frac{U^2N^3}{M^{32}}.
\end{equation}
\end{theorem}

We suggested in~\cite[Subsection~4.1]{D} that by considering joint
neighbors of three vertices one might be able to go down to
$M\gaa N^{1/12}$. This would have brought us precisely to
$\lambda=N^{1/3}$. It turns out that three vertices suffice to go
below this value of $\lambda$.

How much freedom do we have in choosing these three vertices? Recall
that in~\cite{D} we started by identifying popular pairs of vertices in
the graph associated with~\eqref{hyp}. The three cases discussed
in~\cite[Subsection~3.4]{D}, depending on the sizes of the parameters
$D,P,F$, are replaced here by the following dichotomy. Roughly speaking,
we ask how many of the subgrids of a given grid are occupied by the
$t$'s. If sufficiently many are occupied, we can afford to pick our
three vertices on the same grid, one on each of three distinct subgrids.
It is this feature that allows us to circumvent Conjecture~4.1 in~\cite{D}. If
this never happens, we can estimate the number of edges
directly, without ever having to find a popular pair.

We use the very same Fej\'er kernel in the $x$ variable in both
arguments. The argument in Section~\ref{fewsec} is global. In estimating
the total number of edges it is crucial that we can sum over all
$q\sim Q$ in Lemma~\ref{sieve}. In Section~\ref{choose} the argument is
local. Having picked our three vertices, we seek an upper
bound on the number of their joint neighbors.
Here we use Fourier analysis to count the possible $x$'s
for each fixed choice of the three denominators, taking advantage of a
linear relation between them imposed by the $t$'s.

\begin{proof}[Proof of Theorem~\ref{maximal} assuming Theorem~\ref{main}]
Let $N^{5/16}\le\lambda=MN^{1/4}\le N^{1/2}$. Pick a maximal
$1/N$-separated subset $x_1,\ldots,x_R$ of the level set and for each
$x_r$ pick $t_r$ at which the supremum is attained. Let $w$ be a real-valued
smooth function supported on $[-2,2]$, equal to one on $[0,1]$.
Write $z_r=(x_r,t_r)$ and
\[
 \mathcal K(x,t)=\sum_{n\in\Z} w(n/N)^2 e(nx+n^2t).
\]
Picking $|c_r|=1$ so that $c_r\sum_{n=1}^N a_ne(nx_r+n^2t_r)$ is
positive, we get by Cauchy--Schwarz
\[
 R^2M^2N^{1/2}\le
 \sum_{n\in\Z}w(n/N)^2\left|\sum_{r=1}^R c_re(nx_r+n^2t_r)\right|^2
 \le\sum_{r,r'=1}^R|\mathcal K(z_r-z_{r'})|.
\]
Summing over the dyadic pieces in~\cite[Lemma~2.2]{D} we get
\[
 |\mathcal K(x,t)|\lesssim_\epsilon
 N^{1/2}\sum_{Q,2^l}2^{l/2}\,
 \widetilde 1_{S_{Q,l}(N^\epsilon)}(x,t)+N^{-100},
\]
where the summation is over the $Q,2^l$ in Conjecture~\ref{counting}. Since
there are $O(\log^2(2N))$ choices for $Q,2^l$, we get~\eqref{hyp} for
some such choice, with $S_{Q,l}(N^\epsilon)$ in place of $S_{Q,l}$.
By Theorem~\ref{main} and the maximality of our set of $x_r$'s we have
\[
 |\{x\in\T:\mathcal M a(x)\ge\lambda\}|
 \le \frac{2R}{N}\laa N^{2\epsilon}
 \left(\frac1{M^4}+\frac{N^2}{M^{32}}\right)
 =N^{2\epsilon}\left(\frac{N}{\lambda^4}+\frac{N^{10}}{\lambda^{32}}\right).
\]
We may drop the factor $N^{2\epsilon}$. Indeed, given $\eta>0$, we may first pick
$\epsilon<\min(\eta/4,1/14)$, then use $\eta/2$ in the definition of $\laa$.
The two terms are equal when $\lambda=N^{9/28}$, and the first one
dominates for larger $\lambda$. This proves~\eqref{level}.

Note that the second term is one when $\lambda=N^{5/16}$. Thus
\begin{align*}
 \int_\T|\mathcal M a|^4
 &\le N^{5/4}+4\int_{N^{5/16}}^{N^{1/2}}\lambda^3
 |\{x:\mathcal M a(x)\ge\lambda\}|\,d\lambda\\
 &\laa N^{5/4}+\int_{N^{5/16}}^{N^{1/2}}
 \left(\frac N\lambda+\frac{N^{10}}{\lambda^{29}}\right)\,d\lambda
 \lesssim N^{5/4}.\qedhere
\end{align*}
\end{proof}

\begin{remark}
The same computation with $p=16/3$ in place of $4$ gives
$A_{p,1}(N)\laa N^{5/16}$, since $p/2-1=5p/16$. By H\"older's
inequality and interpolation with the trivial $L^\infty$ bound we get
\[
 A_{p,1}(N)\laa N^{5/16}+N^{1/2-1/p}.
\]
In particular the example with equal coefficients and $t=0$ already
gives the right answer, up to $N^\epsilon$ losses, for $p\ge16/3$.
\end{remark}

\subsection*{Methodology}
The starting point for this investigation was the proof architecture
introduced by the author in~\cite{D}, in particular the suggestion made
in Subsection~4.1 of using three vertices, together with some related
unpublished notes of the author outlining ways to improve the estimates
in that paper.

The argument presented here grew out of extensive interaction between
the author and successive generations of ChatGPT, versions 5.6 through
6.3. This includes, in particular, the dichotomy introduced in
Section~\ref{grids} and the arguments in Sections~\ref{fewsec}
and~\ref{choose}. The author directed the investigation and participated
in the successive refinements of the argument. ChatGPT was also used
extensively in preparing the figures suggested by the author, checking
the literature and scrutinizing the proofs for possible gaps. The
arguments have been mostly written by the author. The author takes
full responsibility for the contents of the paper.

\section{The graph associated with \texorpdfstring{\eqref{hyp}}{(\ref{hyp})}}

Assume~\eqref{hyp} with $S_{Q,l}(U)$ in place of $S_{Q,l}$, where
$1\le U\le N^{1/14}$. As in~\cite{D}, write
\begin{equation}\label{K}
 K=\frac{2^{l/2}}{M^2}.
\end{equation}
Since the sum in~\eqref{hyp} is at most $R^2$, we may assume $K\gaa 1$.
In particular $M^4\laa 2^l$. If $2^{4l}<UN$, then $M^{16}\laa UN$
and $R\le N+1\laa U^2N^3/M^{32}$. Thus we may assume
\begin{equation}\label{scales}
 M^4\laa 2^l,\qquad 2^{4l}\ge UN,\qquad Q\lesssim \frac{N}{2^l},\qquad
 \frac{NK^2}{2^l}=\frac{N}{M^4}.
\end{equation}
The contribution of the diagonal in~\eqref{hyp} can be ignored. Indeed,
if it accounts for at least half the sum we get
$R\laa K\lesssim N^{1/2}/M^2\le N/M^4$.

Let $G_0$ be the graph with vertices $z_r$, $1\le r\le R$. We draw an edge
between two distinct vertices $v,w$ if
$\widetilde 1_{S_{Q,l}(U)}(v-w)=1$. Thus
\begin{equation}\label{edges}
 E_0=|E(G_0)|\gaa R^2/K.
\end{equation}
For $v=(x_v,t_v)$, $w=(x_w,t_w)$ joined by an edge we write
$(v-w)\bsq(a,b,q)$ if
\begin{equation}\label{edge}
 q\sim Q,\qquad (a,q)=1,\qquad
 \norm{t_v-t_w-\frac aq}\le\frac{1}{2^lqN},\qquad
 \norm{x_v-x_w-\frac bq}\le\frac{U}{2^lq}.
\end{equation}
Note that, by~\eqref{scales}, $q$ is uniquely determined for $N$ sufficiently
large, as are $a,b$ modulo $q$. We write $q_{vw}=q_{wv}=q$,
with the understanding that $(w-v)\bsq(-a,-b,q)$.

Let us recall what led us in~\cite[Subsection~4.1]{D} to the exponent
$1/12$. The idea was to use the large number of edges in~\eqref{edges}
to find three vertices with many joint neighbors. An upper bound on the
number of these neighbors, coming from arithmetic considerations, would
then lead to an upper bound on $R$.

Assume that $v=(x,t)$ is a joint neighbor of $v_i=(x_i,t_i)$,
$1\le i\le3$, and write \mbox{$(v_i-v)\bsq(a_i,b_i,q_i)$}.
With $\delta=1/(2^lQN)$ we have on $\T^2$
\[
 (t_2-t_1,t_3-t_1)=
 \left(\frac{a_2}{q_2}-\frac{a_1}{q_1},
       \frac{a_3}{q_3}-\frac{a_1}{q_1}\right)+O(\delta).
\]
How many choices can there be for the six integers on the right? And,
for each such choice, how many possibilities are there for $x$? The
latter question will involve the inequalities for the $x$'s in~\eqref{edge}.

As for the first question, there are $O(Q^6)$ six-tuples, taking the
$a_i$'s modulo $q_i$. Partition $\T^2$ into squares of side length
$\delta$. Each six-tuple contributes to $O(1)$ squares, so the average
number of six-tuples per square is at most a constant times~$J^2$, where
\[
 J=Q^3\delta=\frac{Q^2}{2^lN}.
\]
Since $J\lesssim N/2^{3l}\laa N/M^{12}$, this average is $\laa1$ when
$M\gaa N^{1/12}$.

Of course, there is no reason to expect that the pair of differences
associated with three vertices having many joint neighbors is generic.

In Conjecture~4.1 of~\cite{D} we asked, under certain restrictions on the
denominators, for an estimate uniform in the two separated differences.
Here we are free to choose $v_1,v_2,v_3$. We will insist that
both differences be within $O(\delta)$ of fractions with the same
denominator $q\sim Q$. If we cannot find such a triple with
sufficiently many joint neighbors, we will prove~\eqref{width} without
ever having to find a popular pair.

More precisely, we will prove that at least one of the following holds
\begin{align}
 E_0&\laa \frac{U}{2^l}\,(R^2+KNR),\label{few}\\
 \frac{R}{K^3}&\laa \frac{U^2N}{2^{2l}}\,J^2.\label{many}
\end{align}
The left hand side of~\eqref{many} is a purely graph theoretic lower
bound on the number of joint neighbors. The right hand side is what we
would get if we could use the average $J^2$ as an upper bound on the
number of six-tuples, and allow for each of them $\laa U^2N/2^{2l}$
choices of~$x$. We will arrive at this estimate without having to answer
the two questions separately.

Let us see why either estimate suffices. In the first case we
combine~\eqref{edges} with~\eqref{few} and absorb the term $UR^2/2^l$, since
\[
 \frac{UK}{2^l}=\frac{U}{2^{l/2}M^2}
 \le\left(\frac{U^7}{N}\right)^{1/8}\le N^{-1/16}.
\]
This gives $R\laa UNK^2/2^l=UN/M^4$.

In the second case we get
\[
 R\laa U^2\,\frac{NK^2}{2^l}\,\frac{KJ^2}{2^l}.
\]
Since
\begin{equation}\label{power}
 \frac{KJ^2}{2^l}\lesssim
 \frac{N^2}{M^2\,2^{13l/2}}\laa\frac{N^2}{M^{28}},
\end{equation}
this gives $R\laa U^2N^3/M^{32}$. Note that $N^2/M^{28}\le1$
precisely when $M\ge N^{1/14}$.

Let us pause to see why we can go below $1/12$. Recall that we were
led to this exponent by asking that $J^2\laa1$. Let $U=1$. Since
$NK^2/2^l=N/M^4$, all we need in~\eqref{many} to recover~\eqref{goal}
is $J^2\laa 2^l/K$.

Take for example $M=N^{1/14}$, $2^l=M^4$, $Q=N/2^l$, with $N$ a power
of~$2^{14}$. Then $K=1$ and $J^2=2^l=N^{2/7}$.
Thus we can afford an average of $N^{2/7}$ six-tuples per square.
Note also that here $Q=N^{5/7}$, outside the range $Q\le N^{2/3}$ considered in
Conjecture~4.1 of~\cite{D}.

\section{Grids and subgrids}\label{grids}

We first pass from $G_0$ to a subgraph $G$ by successively deleting
vertices of degree smaller than $E_0/(2R)$. We lose at most $E_0/2$ edges.
We keep the notation $R$ for the original number of vertices and denote
by $\cN(v)$ the set of neighbors of $v$ in $G$.

\begin{figure}[!htbp]
\centering
\begin{tikzpicture}[line cap=round,
  tine/.style={line width=1.05pt},
  other/.style={draw=black!48,line width=.42pt},
  handle/.style={line width=.65pt,dash pattern=on 3pt off 1.9pt},
  denom/.style={font=\small,fill=white,inner sep=1.1pt}]
  \foreach \x/\Qref/\divisor/\first/\last in {0/20/4/90/150,7.25/21/3/30/90}{
    \begin{scope}[xshift=\x cm]
      \foreach \angleA/\qedge in {180/20,150/16,120/28,90/24,60/18,30/27,0/21}{
        \coordinate (w) at (\angleA:2.68);
        \ifnum\qedge=\Qref
          \draw[handle] (0,0) -- (w) node[pos=.59,denom,inner xsep=2.5pt] {$q=\Qref$};
          \fill (w) circle (2pt) node[below=3pt] {$w_0$};
          \draw (w) circle (4.2pt);
        \else
          \pgfmathtruncatemacro{\kept}{(\angleA>=\first) && (\angleA<=\last)}
          \ifnum\kept=1
            \draw[tine] (0,0) -- (w) node[pos=.68,denom] {$\qedge$};
            \fill (w) circle (2.65pt);
          \else
            \draw[other] (0,0) -- (w) node[pos=.68,denom,text=black!70] {$\qedge$};
            \fill[black!48] (w) circle (2.1pt);
          \fi
        \fi
      }
      \fill (0,0) circle (2.7pt) node[below=2pt] {$v$};
      \draw[thin] ({\first-5}:2.91) -- ({\first-5}:3.01)
           arc[start angle=\first-5,end angle=\last+5,radius=3.01cm] -- ({\last+5}:2.91);
      \node at ({(\first+\last)/2}:3.64) {$\mathcal N(v;\Qref)$};
      \node at (0,-.94) {$d(v,\Qref)=\divisor$};
    \end{scope}
  }
\end{tikzpicture}

\caption{The same seven edges incident to $v$, labeled by their
denominators ($Q=16$). In either case, fixing $q_{vw}=q$ would leave
us with $w_0$ alone. Fixing $(q,q_{vw})=d(v,q)$ gives the three edges
in bold. Note that the edge labeled $24$ is retained both times.}
\label{fig:forks}
\end{figure}
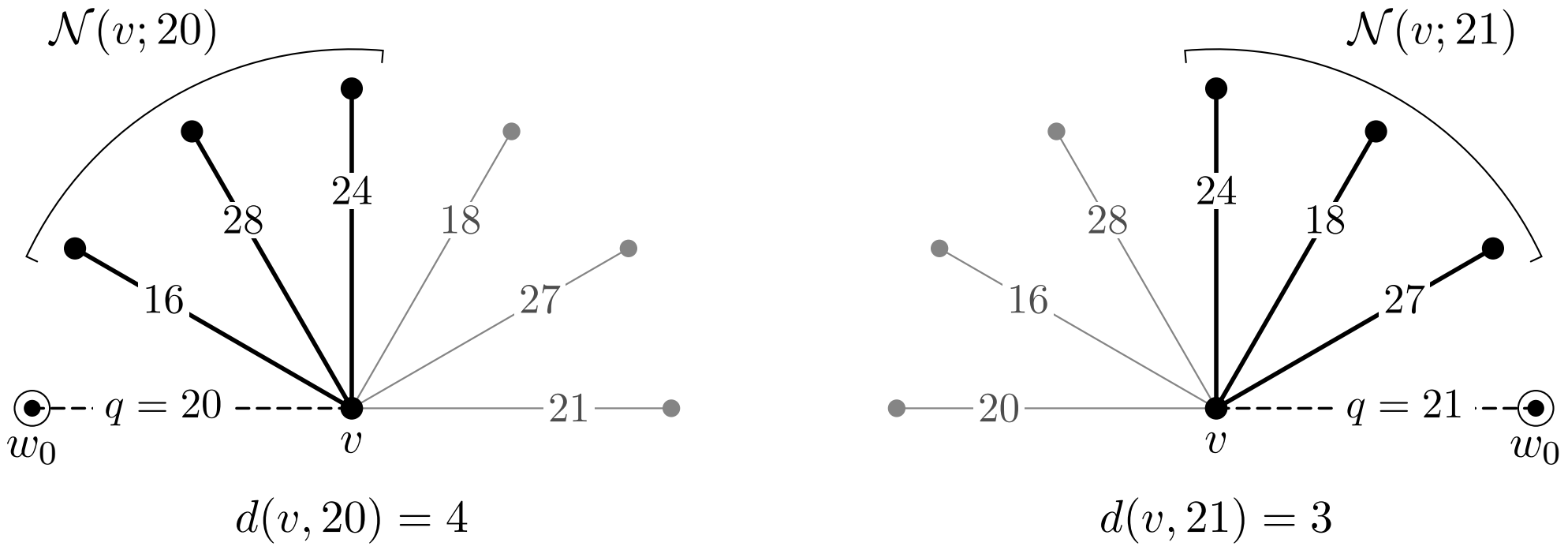

Fix a vertex $v$ of $G$ and a denominator $q$ occurring at $v$, that is,
$q=q_{vw_0}$ for some $w_0\in\cN(v)$. We would like to use the other
edges incident to $v$. If we insist that $q_{vw}=q$, we may be left with
very few $w\in\cN(v)$. We can however fix the value $d=d(v,q)$ of
$(q,q_{vw})$ at very little expense. The role of $d(v,q)$ is similar
to that of the parameter $d=(q_1,q_2)$ we fixed in passing from the
fork $S$ to $S'$ in~\cite[Subsection~3.6, p.~23]{D}.
See Figure~\ref{fig:forks}.

Write, with $\tau$ denoting the divisor function,
\[
 T=\max_{q\sim Q}\tau(q)\laa1,\qquad D=\frac{E_0}{2RT}\gaa\frac RK.
\]
\begin{lemma}\label{select}
For each $q$ occurring at $v$ one can fix a divisor $d=d(v,q)$ of $q$ so that
\begin{equation}\label{Nq}
 |\cN(v;q)|\ge D,\qquad
 \cN(v;q):=\{w\in\cN(v):(q,q_{vw})=d(v,q)\}.
\end{equation}
For each $v$ we have
\[
 |\mathcal D(v)|\le T^2,\qquad
 \mathcal D(v):=\{d(v,q):q\text{ occurs at }v\}.
\]
\end{lemma}
\begin{proof}
For each $q$ as above pick a most popular value $d=d(v,q)$ of
$(q,q_{vw})$, as $w$ ranges over $\cN(v)$. This proves~\eqref{Nq}, since
$\deg_G(v)\ge DT$ and $\tau(q)\le T$. To see the second assertion, note
that for each $d\in\mathcal D(v)$ at least $\deg_G(v)/T$ of the $q_{vw}$,
counted with multiplicities, are divisible by $d$. Thus
\[
 |\mathcal D(v)|\frac{\deg_G(v)}T
 \le \sum_{d\in\mathcal D(v)}\sum_{w\in\cN(v)}1_{d\mid q_{vw}}
 \le \sum_{w\in\cN(v)}\tau(q_{vw})\le T\deg_G(v).\qedhere
\]
\end{proof}

Note that in Figure~\ref{fig:forks} it is the edge $vw_0$ that
gives us $q$, yet in neither case does $w_0$ belong to $\cN(v;q)$.
Indeed, $w_0\in\cN(v;q)$ if~and~only~if $d(v,q)=q$. In
Section~\ref{fewsec}, $q$ will be the denominator of the edge we are
counting. In Section~\ref{choose}, $q$ will be the denominator of the
grid on which we pick our three vertices. It occurs at each of them,
yet, as we will see, none of the three edges joining them to a joint
neighbor in~\eqref{popbound} can have denominator $q$.

Let us now fix $q\sim Q$, $d\mid q$ and an interval
$I=[\theta,\theta+1/(2^lN))$ in $\T$. Denote by $V(q,d,I)$ the set of
vertices $v$ at which $q$ occurs, for which $d(v,q)=d$ and $qt_v\bmod1\in I$.
The $t_v$'s are within $\delta=1/(2^lQN)$ of a translate of the $q$-grid
\begin{equation}\label{grid}
 \mathcal G_{q,\theta}=\left\{\frac{\theta+a}{q}:0\le a<q,\ a\in\Z\right\},
 \qquad t_v=\frac{\theta+\alpha_v}{q}+O(\delta).
\end{equation}
Here $\alpha_v$ is the value of $a$ corresponding to $v$. More precisely,
choosing a suitable lift of $t_v$ we have $0\le\alpha_v<q$ and
$0\le qt_v-\theta-\alpha_v<1/(2^lN)$. There is of course no relative
primality assumption on $\alpha_v$ and $q$.

Write $q=dm$ and split $\mathcal G_{q,\theta}$ into $m$ subgrids,
each consisting of $d$ points,
\[
 \mathcal G_r=\left\{\frac{\theta+r}{q}+\frac jd:0\le j<d,\ j\in\Z\right\},
 \qquad r=0,\ldots,m-1.
\]
We say that $v\in V(q,d,I)$ belongs to $\mathcal G_r$ if
$\alpha_v\equiv r\pmod m$. Denote by $P=P(q,d,I)$ the number of
occupied subgrids. In other words
\[
 P(q,d,I)=|\{\alpha_v\bmod m:v\in V(q,d,I)\}|\le m.
\]

Let us first assume that $PD<4R$ for each choice of $q,d,I$.
Multiplication by $d$ modulo one maps all $d$ points of $\mathcal G_r$
to $(\theta+r)/m$. Thus, no matter how many vertices $v$ belong to
$\mathcal G_r$, their $dt_v\bmod1$ lie in a single interval of length
$O(d\delta)$. We need at most $P<4R/D\laa K$ such intervals to account
for all of $V(q,d,I)$. This is what we will use in~\eqref{linktwo}.

Suppose now that $PD\ge4R$ for some choice of $q,d,I$.
Pick one vertex, any one,
from each of the $P$ occupied subgrids. Each has at least $D$ neighbors
in~\eqref{Nq}, so the average vertex belongs to at least four of these
sets of neighbors. It is then an easy matter to find three of our $P$
vertices $v_1,v_2,v_3$ with $\gaa R/K^3$ joint neighbors.
What do we gain by picking the $v_i$'s on distinct subgrids? For each
of these joint neighbors we will obtain a linear relation between the denominators
of the three edges. Since the $\alpha_{v_i}$'s are distinct modulo $m$,
it will follow from~\eqref{hcong} that none of the three coefficients
$h_{23},h_{31},h_{12}$ vanishes.

\begin{remark}
There is a related observation in~\cite[Remark~3.29]{D}. In the notation
used there, fixing $q_2$ forced $p\mid a_2-a_2'$ for any two admissible
numerators. Thus the $a_2/q_2$ belonged to one subgrid with $q_2/p$
elements. We pointed out there that even knowing $t$ exactly tells us
very little about the number of $x$'s associated with it. In the next
section we will use the bound on the number of occupied subgrids to
estimate how many sets $Y$ can be paired with a given set $X$
in~\eqref{linktwo}, irrespective of their cardinalities.
\end{remark}

\section{The case of few occupied subgrids}\label{fewsec}

We assume throughout this section that
\begin{equation}\label{assumefew}
 P(q,d,I)<4R/D\qquad\text{for each }q,d,I.
\end{equation}
Let us first see what we lose by ignoring the $t$ component in~\eqref{edge}
altogether. This will indicate where we need to use it.
Let $H=\lfloor c_0 2^l/U\rfloor$, with $c_0$
a sufficiently small absolute constant. By~\eqref{scales},
$2^l/U\ge (N/U^3)^{1/4}$, so $H\sim 2^l/U$ for $N$ sufficiently large.
We use the Fej\'er kernel with the normalization
\begin{equation}\label{Fej}
 F_H(y)=\left|\frac1H\sum_{j=1}^H e(jy)\right|^2
 =\frac1H\sum_{|k|<H}\left(1-\frac{|k|}{H}\right)e(ky).
\end{equation}
All we will use is that $F_H$ is nonnegative, is $\gtrsim1$ for
$\|y\|\le U/2^l+Q/N$, and has Fourier coefficients $O(1/H)$ supported
on $|k|<H$. Indeed $Q/N\lesssim 2^{-l}$, so we can arrange that
$U/2^l+Q/N\le1/(4H)$. For $0<\|y\|\le1/(4H)$ we have
$|\sin(\pi Hy)|\ge2H\|y\|$ and $|\sin(\pi y)|\le\pi\|y\|$.
The extra $Q/N$ will be needed in Subsection~\ref{spatial}.

\begin{samepage}
\begin{lemma}\label{sieve}
For any subset $X$ of the original $R$ vertices let
\[
 S_q(X)=\sum_{k=1}^{H}\left|\sum_{v\in X}e(kqx_v)\right|^2.
\]
Then
\[
 \sum_{q\sim Q}S_q(X)\laa N|X|.
\]
\end{lemma}
\end{samepage}
\begin{proof}
Each $1\le n\le 2QH\lesssim N$ can be written in at most
$\tau(n)\laa1$ ways as $kq$. Expanding the square and summing a geometric
progression
we find that
\[
 \sum_{n=1}^{2QH}\left|\sum_{v\in X}e(nx_v)\right|^2
 \lesssim\sum_{v,w\in X}\min\{N,\|x_v-x_w\|^{-1}\}
 \lesssim N\log(2N)|X|.
\]
Indeed, for fixed $v$ there are $O(1)$ choices of $w$ with
$j/N\le\|x_v-x_w\|<(j+1)/N$ for each~$j\ge0$, by the separation
assumption. This also holds when the $x$'s are separated in $[0,1]$,
as an interval crossing 0 splits into two intervals. The term $j=0$
costs $O(N)$ and the remaining terms cost $O(\sum_{j=1}^N N/j)$.
\end{proof}

Taking $X$ to be the whole set of vertices and using only the information
on $x_v-x_w$ in~\eqref{edge}, we get
\begin{equation}\label{xonly}
 E_0\lesssim\sum_{q\sim Q}\sum_{v,w\in X}F_H(q(x_v-x_w))
 \lesssim\frac1H\left(QR^2+\sum_{q\sim Q}S_q(X)\right)
 \laa\frac1H(QR^2+NR).
\end{equation}
For $U=1$ we recognize the exponent $1/8$ in the discussion following~(10)
in~\cite{D}. Indeed, to absorb the first term using~\eqref{edges}
we need a power saving in
\[
 \frac{KQ}{H}\lesssim\frac{N}{M^2\,2^{3l/2}}\laa\frac{N}{M^8}.
\]
As pointed out there, the estimate for $R$ can actually fail if we
disregard the $t$'s.

Compare~\eqref{xonly} with~\eqref{few}. The second term is even better
than what we need. We can afford to lose a factor of $K$ in this term
if we can get rid of the factor of $Q$ in the first one. Note that the
latter comes entirely from $k=0$.

Here is how we use the information on the $t$'s. For each integer
$1\le d<2Q$ write
\[
 V_d=\{v\in V(G):d\in\mathcal D(v)\}.
\]
Thus $v\in V_d$ if $d(v,q)=d$ for at least one of the $q$'s occurring
at $v$. Let $\mathcal B_d$ be a partition of $\T$ into
$\lceil1/(d\delta)\rceil$ intervals of equal length $\sim d\delta$.
For $B\in\mathcal B_d$ write
\[
 X=X(d,B)=\{v\in V_d:dt_v\bmod1\in B\}.
\]
In sums over $X$ we count each pair $(d,B)$ for which $X(d,B)$ is
nonempty, even if different pairs give rise to the same set of vertices.

Fix a vertex $v$. For each $d\in\mathcal D(v)$ there is
precisely one $B\in\mathcal B_d$ for which $v\in X(d,B)$,
irrespective of how many $q$'s give rise to
this $d$. Thus by Lemma~\ref{select}
\begin{equation}\label{classmass}
 \begin{aligned}
 \sum_X|X|&=\sum_{1\le d<2Q}\sum_{B\in\mathcal B_d}|X(d,B)|
           =\sum_{1\le d<2Q}|V_d|\\
          &=\sum_{v\in V(G)}|\mathcal D(v)|\le T^2R\laa R.
 \end{aligned}
\end{equation}

We have fixed the whole collection of $X$'s once and for all. Each
oriented edge $vw$ of $G$ with $q_{vw}=q$ determines a unique ordered
pair $(X,Y)$, with $v\in X$ and $w\in Y$, as~follows. Pick $d=d(v,q)$
and let $B$ be the unique interval in $\mathcal B_d$ containing
$dt_v\bmod1$. This gives us $X=X(d,B)$. We do the same at $w$ to get
$Y=X(d',B')$, with $d'=d(w,q)$ and $d't_w\bmod1\in B'$. Of course
$d$ and $d'$ need not coincide.

Take for example the vertex $v$ in Figure~\ref{fig:forks}. Since
$d(v,20)=4$ and $d(v,21)=3$, $v$ belongs to both $V_4$ and $V_3$.
For the edge labeled $20$ we have $X=X(4,B_4)$, where
$4t_v\bmod1\in B_4$, while for the edge labeled $21$ we have
$X=X(3,B_3)$, where $3t_v\bmod1\in B_3$.

\begin{figure}[htbp]
\centering
\begin{tikzpicture}[line cap=round, >=Latex,
  group/.style={draw=black!64,line width=.45pt},
  vertex/.style={circle,fill=black,inner sep=0pt,minimum size=4pt}]
\node at (1.65,2.02) {$q=q_2$};
\draw[group] (0,0) ellipse (.65 and 1.67);
\node[left] at (-.70,0) {$X$};
\foreach \n/\y in {1/1.27,3/0,6/-1.27}{
  \draw[group] (3.22,\y) ellipse (.70 and .48);
  \node[right] at (3.94,\y) {$Y_{\n}$};
}
\foreach \n/\s/\t in {1/.17/1.33,2/.36/.75,3/.23/.25,4/.38/-.36,5/.21/-1.16}
  \node[vertex] (v\n) at (\s,\t) {};
\foreach \n/\s/\t in {1/3.10/1.53,2/2.88/1.22,3/3.16/.99,4/2.93/.18,5/3.06/-.23,6/2.93/-1.22}
  \node[vertex] (w\n) at (\s,\t) {};
\foreach \i/\j in {1/1,1/2,2/3,3/4,4/5,5/6}
  \draw[semithick] (v\i) -- (w\j);
\foreach \s/\t in {-.24/.90,-.29/-.08,-.18/-.86,3.56/1.31,3.57/.10,3.52/-1.09,3.33/-1.52}
  \node[vertex] at (\s,\t) {};
\draw[-{Implies[length=5pt,width=8pt]},double,double distance=1.6pt,line
width=.42pt]
   (4.78,0) -- (5.47,0);
\begin{scope}[shift={(6.50,1.21)},x=.72cm,y=-.81cm]
  \fill[black!10] (0,1) rectangle (7,2);
  \fill[black!10] (2,0) rectangle (3,3);
  \fill[black!20] (2,1) rectangle (3,2);
  \foreach \n in {1,...,7} \node at (\n-.5,-.52) {$Y_{\n}$};
  \foreach \n in {1,...,3} \node at (-.56,\n-.5) {$q_{\n}$};
  \foreach \c in {0,...,7} \draw[black!31,thin] (\c,0)--(\c,3);
  \foreach \r in {0,...,3} \draw[black!31,thin] (0,\r)--(7,\r);
  \foreach \r/\c in {1/2,1/5,3/4,3/7}
    \fill[black!65] (\c-.5,\r-.5) circle[radius=2.2pt];
  \foreach \c in {1,3,6} \fill (\c-.5,1.5) circle[radius=2.55pt];
  \draw[->,thin] (7.06,1.5)--(7.62,1.5);
  \node[align=center,font=\small] at (8.33,1.5) {$\lessapprox K$\\[2pt]\eqref{linktwo}};
  \draw[->,thin] (2.5,3.06)--(2.5,3.54)
    node[below,font=\small] {$\lesssim 1$\quad\eqref{linkone}};
\end{scope}
\end{tikzpicture}
\caption{Fix $X$. The picture on the left illustrates only the row
$q=q_2$ in the table on the right. The other two rows correspond to
edges not depicted here. We put a dot in row $q$ and column $Y$ if
$(X,Y)\in\mathcal P_q$. Note that the six edges on the left give rise
to only three dots.}
\label{fig:XY}
\end{figure}
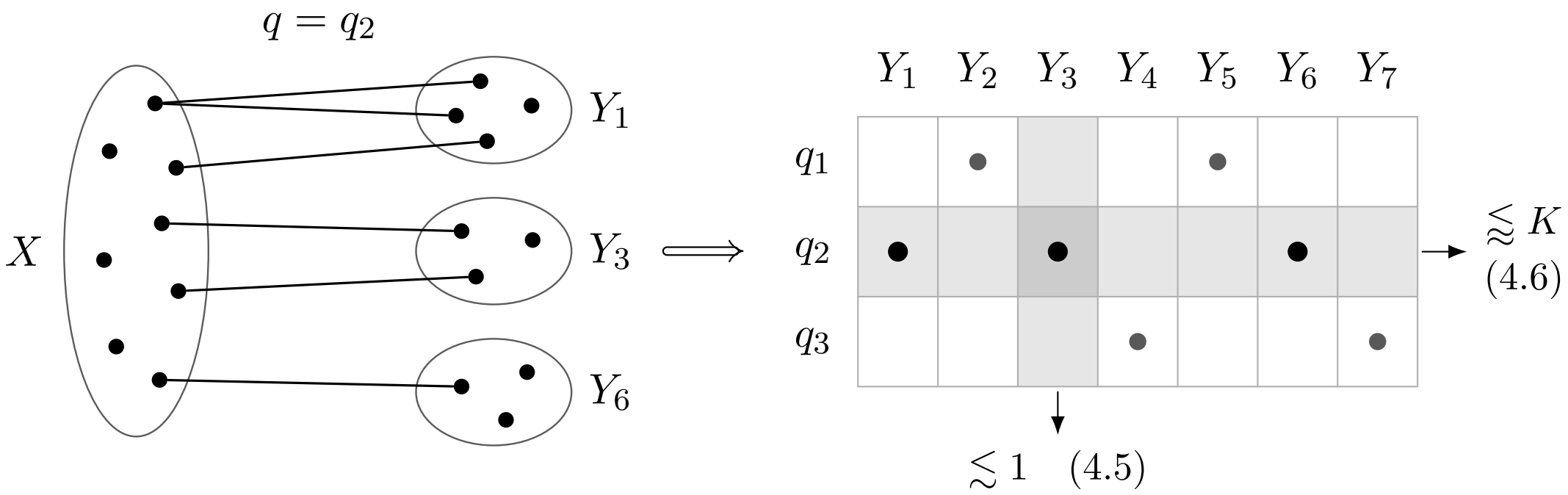

Several edges with the same denominator $q$ may give rise to the same
pair $(X,Y)$, as illustrated in Figure~\ref{fig:XY}. Let $\cP_q$ be the
set of distinct pairs so obtained. Clearly $(X,Y)\in\cP_q$ if~and~only~if
$(Y,X)\in\cP_q$. Since $F_H\ge 0$, in counting the edges
giving rise to $(X,Y)$ we may sum over all of $X\times Y$.
We can then sum in $q$ keeping $X$ fixed, as in Lemma~\ref{sieve}.

\begin{lemma}\label{links}
We have
\begin{align}
 \#\{q\sim Q:(X,Y)\in\cP_q\}&\lesssim1
       &&\text{for each } X,Y,\label{linkone}\\
 \#\{Y:(X,Y)\in\cP_q\}&\laa K
       &&\text{for each } q,X,\label{linktwo}
\end{align}
where we recall that $K=2^{l/2}/M^2$.
\end{lemma}
\begin{proof}
Let $X=X(d,B)$ and $Y=X(d',B')$. Assume $(X,Y)\in\cP_q$, and pick
an edge $vw$ giving rise to this pair. As both $d,d'$ divide $q$, so
does $h=\lcm(d,d')$. Since $dt_v\in B$ and $d't_w\in B'$ modulo one,
\[
 h(t_v-t_w)\in\frac hd\,B-\frac h{d'}\,B'\pmod1.
\]
The interval on the right has length $O(h\delta)$ and is independent of
$q$. By~\eqref{edge}, up to enlarging this interval by $O(h\delta)$, it
also contains $a/(q/h)$. This fraction is reduced. Distinct reduced
fractions modulo one with denominators at most $2Q/h$ are separated by
at least $h^2/(4Q^2)$. Since
\[
 \frac{h\delta}{h^2/Q^2}=\frac{Q}{h2^lN}
 \lesssim\frac{1}{h2^{2l}}\le\frac{1}{N^{1/2}},
\]
there is at most one such fraction for $N$ sufficiently large. Its
denominator is $q/h$, so in fact $X,Y$ determine $q$ uniquely. This
proves~\eqref{linkone}.

\begin{samepage}
Note that so far we have made no use of~\eqref{assumefew}. To
prove~\eqref{linktwo} fix $q$ and~$X$. Since $qt_v\in(q/d)B$ modulo one
and $\|qt_v-qt_w\|\le1/(2^lN)$, all possible $qt_w$ lie in $O(1)$
intervals $I$ as in Section~\ref{grids}. There are at most $T$ choices
for $d'=d(w,q)$, as $d'\mid q$. Fixing $d',I$, we have $w\in V(q,d',I)$.
By~\eqref{assumefew} there are fewer than $4R/D$ occupied subgrids.
Each determines $d't_w$ up to $O(d'\delta)$, thus $B'$ up to $O(1)$
choices. This gives the desired bound $O(TR/D)\laa K$ for the number
of $Y$'s.\qedhere

\end{samepage}
\end{proof}

\begin{proposition}\label{fewprop}
Assumption~\eqref{assumefew} implies~\eqref{few}.
\end{proposition}
\begin{proof}
Fix $q$ and $(X,Y)\in\cP_q$. We may count all edges $vw$ with
$v\in X$, $w\in Y$ and $q_{vw}=q$, including those that give rise to
a different pair. For each such edge~\eqref{edge} gives
$\|q(x_v-x_w)\|\le U/2^l$, so $F_H(q(x_v-x_w))\gtrsim1$. Since
$F_H$ is nonnegative, the number of these edges is at most a constant times
\begin{align*}
 \sum_{v\in X,w\in Y} F_H(q(x_v-x_w))
 &\le \frac{|X|\,|Y|}{H}
 +\frac{2}{H}\sum_{k=1}^{H}
 \left|\sum_{v\in X}e(kqx_v)\right|\,\left|\sum_{w\in Y}e(kqx_w)\right|\\
 &\le \frac1H\big(|X|\,|Y|+S_q(X)+S_q(Y)\big).
\end{align*}
To see the first inequality, insert~\eqref{Fej} and sum separately in
$v$ and $w$. The term $k=0$ gives $|X|\,|Y|/H$. For $1\le k<H$ the
terms corresponding to $k$ and $-k$ are conjugate. We bound their sum
by twice the absolute value of either one and use $1-k/H\le1$.
For the second inequality we use $2|ab|\le |a|^2+|b|^2$.

Referring to Figure~\ref{fig:XY}, fix $X$. For the term corresponding
to $k=0$, each dot in column $Y$ contributes $|X|\,|Y|/H$. By~\eqref{linkone}
there are $O(1)$ such dots. For the term involving
$S_q(X)$, each dot in row $q$ contributes $S_q(X)/H$. By~\eqref{linktwo} there
are $\laa K$ such dots. The term involving
$S_q(Y)$ is handled by symmetry.
Recall that $E_0\le2|E(G)|$. Thus
\begin{align*}
 E_0&\lesssim\frac1H\sum_{q\sim Q}\sum_{(X,Y)\in\cP_q}
      \big(|X|\,|Y|+S_q(X)+S_q(Y)\big)\\
 &\laa\frac1H\left(\left(\sum_X |X|\right)^2+
 K\sum_X\sum_{q\sim Q}S_q(X)\right)
 \laa \frac{U}{2^l}\,(R^2+KNR),
\end{align*}
by Lemma~\ref{sieve} and~\eqref{classmass}.
\end{proof}

\begin{remark}\label{widthremark}
The loss of $U$ in the estimate $R\laa UN/M^4$ in this case cannot be
avoided. A slight modification of the example at the end of Section~2
in~\cite{D} will do. Let $q$ be a large prime, $N=q^2$ and $Q$ dyadic
with $Q\le q<2Q$. Take $2^l=Q$, $M=Q^{1/4}$, so that $K=1$. Consider
\[
 z_{b,j}=\left(\frac bq+\frac jN,\frac bq\right),
 \qquad 0\le b<q,\quad 0\le j<\lfloor U\rfloor.
\]
Since $Nx_{b,j}=bq+j$ and $j<q$, the $x_{b,j}$ are $1/N$-separated.
If $b\ne b'$, the difference of the $t$'s is a reduced fraction with
denominator $q$, and the error in the $x$ component is at most
$U/N\le U/(2^lq)$. This accounts for a fraction $1-1/q$ of all ordered
pairs, so \eqref{hyp} holds with $S_{Q,l}(U)$. There are no edges for
$b=b'$ since the time difference is zero.
We may thus assign the same denominator $q$ to all edges. In particular
$d=q$, so we have only one subgrid. Yet $R\sim Uq\sim UN/M^4$.
\end{remark}

\section{Three vertices on the same grid}\label{choose}

\subsection{The choice of the three vertices}
We are left with the case when, for some $q,d,I$,
\[
 P=P(q,d,I)\ge 4R/D.
\]
Fix $q,d,I$ for the remainder of the proof. Pick a subset $\mathcal V$
of $V(q,d,I)$ consisting of one vertex from each of the $P$ occupied
subgrids. Recall that $m=q/d$.

\begin{lemma}\label{popular}
There are three distinct vertices $v_1,v_2,v_3$ of $\mathcal V$ such that
\begin{equation}\label{popbound}
 Z:=\big|\cN(v_1;q)\cap\cN(v_2;q)\cap\cN(v_3;q)\big|\gaa\frac{R}{K^3}.
\end{equation}
\end{lemma}
\begin{proof}
Write
\[
 s(v)=\sum_{w\in\mathcal V}1_{\cN(w;q)}(v).
\]
We sum over the original $R$ vertices, with $s(v)=0$ for those removed
in passing from $G_0$ to~$G$. Thus~\eqref{Nq} gives
\[
 \sum_v s(v)=\sum_{w\in\mathcal V}|\cN(w;q)|\ge PD\ge 4R.
\]
It follows from H\"older's inequality that
\begin{align*}
 \sum_{\substack{w_1,w_2,w_3\in\mathcal V\\\text{distinct}}}
 |\cN(w_1;q)\cap\cN(w_2;q)\cap\cN(w_3;q)|
 &=\sum_v s(v)(s(v)-1)(s(v)-2)\\
 &\ge\frac1{R^2}\left(\sum_v(s(v)-2)_+\right)^3\\
 &\ge\frac{P^3D^3}{8R^2}.
\end{align*}
It suffices to divide by $P^3$ and recall that $D\gaa R/K$.
\end{proof}

Let us compare this with~(48) in~\cite{D}. There we had to make sure
that $t_2$ and $t_3$ were separated by much more than $\delta$. Here
this is automatic. Indeed, write $v_i=(x_i,t_i)$ and $\alpha_i=\alpha_{v_i}$.
We have
\[
 t_2-t_1=\frac{\alpha_2-\alpha_1}{q}+O(\delta),\qquad
 t_3-t_1=\frac{\alpha_3-\alpha_1}{q}+O(\delta),
\]
with $\alpha_1,\alpha_2,\alpha_3$ distinct modulo $m$, thus also modulo
$q$. In particular $\|t_i-t_j\|\gtrsim1/q$ for $i\ne j$.

\begin{remark}
The improvement from $R/K^4$ in~(48) of~\cite{D} to $R/K^3$ in~\eqref{popbound}
has no bearing on the exponent $1/14$. Indeed, with
$R/K^4$ on the left hand side of~\eqref{many} we would have to estimate
$K^2J^2/2^l=J^2/M^4\laa N^2/M^{28}$ in~\eqref{power}. It is the freedom
to prescribe the arithmetic form of the two differences that we will use.
\end{remark}

We fix these three vertices. Our goal is to prove
\begin{equation}\label{strongZ}
 Z\laa \frac{U^2N}{2^{2l}}\,\left(\frac{J}{d^2}\right)^2.
\end{equation}
This combined with~\eqref{popbound} will give~\eqref{many}.

\subsection{An equation for the three denominators}\label{detsection}
\begin{figure}[htbp]
\centering
\begin{tikzpicture}[x=1.04cm,y=0.91cm,>=Latex]
 \draw[black!65,thin] (-.45,0)--(10.45,0);
 \foreach \j in {0,...,10} {\draw[black!65] (\j,-.095)--(\j,.095);}
 \draw[black!65,<->] (3,.37)--(4,.37) node[midway,above,font=\small] {$1/q$};
 \coordinate (z) at (5,-2.35);
 \foreach \j/\i in {2/1,5/2,8/3}{
   \fill[black] (\j,0) circle(2.4pt);
   \node[above=4pt,black] at (\j,0) {$v_{\i}$};
 }
 \draw[black,thick] (2,0)--(z) node[pos=.49,below left,black] {$q_1=d m_1$};
 \draw[black,thick] (5,0)--(z) node[pos=.23,right,black] {$q_2=d m_2$};
 \draw[black,thick] (8,0)--(z) node[pos=.49,below right,black] {$q_3=d m_3$};
 \fill[black] (z) circle(2.6pt) node[below=3pt,black] {$v=(x,t)$};
\end{tikzpicture}

\caption{A joint neighbor $v$ of $v_1,v_2,v_3$. The denominator $q$
of the grid is fixed, while the $q_i$'s may vary with $v$.
We ignore errors of size $O(\delta)$ in $t_i$.}
\label{fig:triple}
\end{figure}
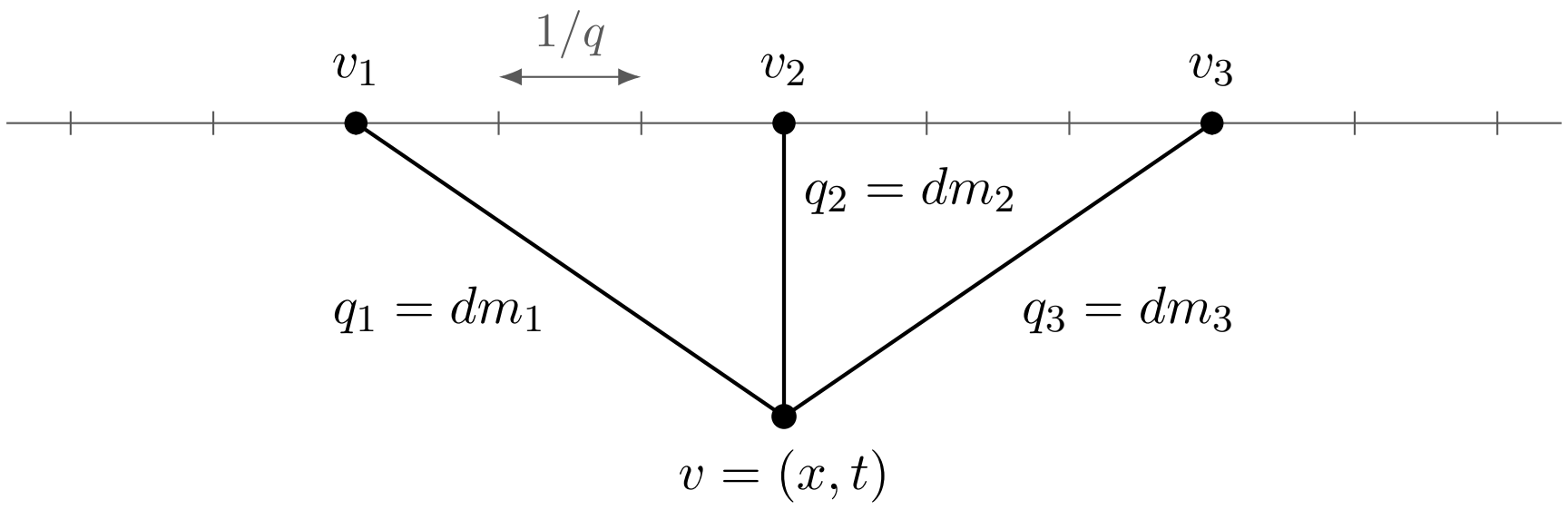

Let $v=(x,t)$ be any of the $Z$ joint neighbors and write
\[
 (v_i-v)\bsq(a_i,b_i,q_i),\qquad i=1,2,3.
\]
Since $v\in\cN(v_i;q)$ we have $(q,q_i)=d$ for each $i$. Thus
\begin{equation}\label{mi}
 q=dm,\quad q_i=dm_i,\quad (m_i,m)=1,\quad m_i\sim m\sim Q/d.
\end{equation}
The $m_i$'s need not be pairwise relatively prime. Note also that $q$
cannot be the denominator of any of the three edges in Figure~\ref{fig:triple}.
Indeed, this would force $d=q$, in which case there is only one subgrid!

Keeping the lifts of the $t_i$'s in~\eqref{grid} and absorbing integer
translations into the $a_i$'s we~can~write
\begin{equation}\label{twotimes}
 t_i=\frac{\theta+\alpha_i}{q}+O(\delta),\qquad
 t_i-t=\frac{a_i}{dm_i}+O(\delta).
\end{equation}
Recall that the $\alpha_i$'s are fixed, while $a_i,m_i$ may vary with $v$.
Subtracting and multiplying by $qm_i$ we get
\begin{equation}\label{u}
 u_i:=\alpha_i m_i-ma_i=(qt-\theta)m_i+O\left(\frac{m_i}{2^lN}\right).
\end{equation}
We thus have three fractions $u_i/m_i$ within $O(1/(2^lN))$ of the
same number $qt-\theta$. It is natural to consider the integers
\[
 h_{ij}=u_im_j-u_jm_i
       =(\alpha_i-\alpha_j)m_im_j-m(a_im_j-a_jm_i).
\]
The two expressions for $h_{ij}$ give, respectively,
\begin{align}
 |h_{ij}|&\lesssim \frac{m_i m_j}{2^lN}
      \lesssim \frac{Q^2}{d^2\,2^lN}=\frac{J}{d^2},\label{hsize}\\
 h_{ij}&\equiv(\alpha_i-\alpha_j)m_i m_j\pmod m.\label{hcong}
\end{align}
This is where we use the fact that the three vertices were picked on
distinct subgrids. Indeed $(m_im_j,m)=1$ and
$\alpha_i\not\equiv\alpha_j\pmod m$ for $i\ne j$, so \eqref{hcong}
implies $h_{ij}\ne0$. In particular there are no such neighbors if
$J/d^2$ is sufficiently small.

\begin{remark}\label{fixedh}
Fix any two vertices $v_i,v_j\in V(q,d,I)$ and a joint neighbor
$v\in\cN(v_i;q)\cap\cN(v_j;q)$. With the notation above we have
\[
 v_i,v_j\text{ belong to the same subgrid}
 \quad\Longleftrightarrow\quad q_i=q_j
 \quad\Longleftrightarrow\quad h_{ij}=0.
\]
Indeed, by~\eqref{hsize} and~\eqref{scales},
\[
 \frac{|h_{ij}|}{m}\lesssim\frac{Q}{d2^lN}
 \lesssim\frac1{d2^{2l}}\le\frac1{N^{1/2}}.
\]
Thus $|h_{ij}|<m/2$ for $N$ sufficiently large. Since $(m_im_j,m)=1$,
\eqref{hcong} shows that $h_{ij}=0$ if~and~only~if
$\alpha_i\equiv\alpha_j\pmod m$. Note also that once $q_i,q_j$ are
fixed, \eqref{hcong} determines $h_{ij}$ independently of $a_i,a_j$.

If $h_{ij}=0$, then $u_i/m_i=u_j/m_j$. Both fractions are reduced,
as $(u_i,m_i)=(ma_i,m_i)=1$ by~\eqref{edge} and~\eqref{mi}, and similarly
for $j$. Thus $m_i=m_j$, so $q_i=q_j$. Conversely, if $q_i=q_j$, then
$m_i=m_j$ divides $h_{ij}$. But $m_i\ge Q/d>m/2$, so $h_{ij}=0$.
\end{remark}

There is one relation between the $m_i$'s which we get for free, namely
$h_{23}m_1+h_{31}m_2+h_{12}m_3=0$. It will be important to divide out
the common divisor of the coefficients. Write $\vu=(u_1,u_2,u_3)$,
$\vm=(m_1,m_2,m_3)$ and
\begin{equation}\label{p}
 c=\gcd(|h_{23}|,|h_{31}|,|h_{12}|),\qquad
 \vp=\frac1c(h_{23},h_{31},h_{12})=\frac{\vu\times\vm}{c}.
\end{equation}
Thus $\vp$ is a primitive integral vector, every coordinate is nonzero, and
\begin{equation}\label{relation}
 p_1m_1+p_2m_2+p_3m_3=0.
\end{equation}
For dyadic $W\ge1$ denote by $\cD_W$ the set of all pairs $(\vp,\vm)$
arising in this fashion with $W\le|\vp|_\infty<2W$. Let $Z(\vp,\vm)$
be the number of joint neighbors giving rise to $(\vp,\vm)$.

Let us return to the six-tuples in Section~2.
The reader may wonder how many choices there are for the
$a_i$'s once the $q_i$'s have been fixed.
We will not need to answer this question. Indeed, by Remark~\ref{fixedh}
the $q_i$'s determine all three $h_{ij}$'s, thus also $\vp$. Moreover, the
inequalities for the $x$'s in~\eqref{edge} make no reference to the
$a_i$'s. Since $x$ determines $v$, we can count the $x$'s once for all
choices of the $a_i$'s.

Suppose for a moment that there were $\laa(J/d^2)^2$ choices for
$(\vp,\vm)$. In order to prove~\eqref{strongZ} it would suffice to
show that for each such choice there are $\lesssim U^2N/2^{2l}$
possibilities for $x$. We will lose a factor of $W$ in the first
estimate. We will recover precisely this factor in the second estimate,
by using~\eqref{relation} a second time.

It is worth explaining why we divided by $c$ in~\eqref{p}
and why we keep track of $W$.
In Subsection~\ref{spatial} Fourier analysis will lead us to count the
integral solutions of
\[
 k_1m_1+k_2m_2+k_3m_3=0,\qquad |\vk|_\infty<H.
\]
We will see that these are precisely the $j\vp$, $j\in\Z$, with
$|j|\,|\vp|_\infty<H$. Taking multiples of $c\vp$ would only account
for those $j$ divisible by $c$. Since $|\vp|_\infty=\max_i|p_i|\sim W$,
there are $O(1+H/W)$ choices for $j$. We will see that $W\lesssim H$,
so this gives us the desired saving of a factor of $W$.

\subsection{Counting the denominators}\label{arithmetic}

\begin{proposition}\label{pairs}
For every dyadic $W\ge1$ we have $|\cD_W|\laa (J/d^2)^2 W$.
\end{proposition}
\begin{proof}
We may assume $\cD_W\ne\varnothing$. In particular $W\lesssim J/d^2$.
Let us first see what happens when $m$ is a prime. Knowing $h_{12}$
determines $m_1m_2$ modulo $m$, by~\eqref{hcong}. This by itself tells us
very little about $m_1$. Knowing all three $h_{ij}$'s determines $m_1^2$
modulo $m$, as
\[
 m_1^2\equiv(m_1m_2)(m_1m_3)(m_2m_3)^{-1}\pmod m.
\]
This leaves at most two choices for $m_1$ modulo $m$, each of which
determines both $m_2$ and $m_3$ modulo $m$. Since $m_i\sim m$, we are
left with $O(1)$ choices for the three integers $m_i$. There~are~$O(W^3)$
choices for $\vp$ and, by~\eqref{hsize}, $O(J/(d^2W))$ choices for $c$.
This suffices, as
\[
 W^3\,\frac{J}{d^2W}\lesssim\left(\frac{J}{d^2}\right)^2 W,
 \qquad\text{using }W\lesssim J/d^2.
\]

Let us now consider the general case. The trouble with dividing by
$\alpha_i-\alpha_j$ in~\eqref{hcong} is that this difference may have
a large common divisor with $m$. We first take care of the divisor
common to all three differences and $m$. Since $(m_im_j,m)=1$, we have
$(h_{ij},m)=(\alpha_i-\alpha_j,m)$. In particular
\[
 \sigma:=(c,m)=\gcd(m,\alpha_1-\alpha_2,\alpha_1-\alpha_3)
\]
is fixed, even though $c$ varies with the neighbor. Write $m=\sigma m_0$
and $c=\sigma s$, so $(m_0,s)=1$. Dividing \eqref{hcong} by $\sigma$ gives
\begin{equation}\label{divide}
 s p_k\equiv A_{ij}m_im_j\pmod{m_0},\quad
 A_{ij}=\frac{\alpha_i-\alpha_j}{\sigma},\quad
 (i,j,k)=(2,3,1),(3,1,2),(1,2,3).
\end{equation}
Here $m_0>1$, as the $\alpha_i$'s are distinct modulo $m$. Fix $s$.
Write $f=(A_{ij},m_0)$.

Let us explain why we singled out $\sigma$. Each of the three
congruences in~\eqref{divide} has its own $f$. We can afford to have $f$
choices for $m_im_j$ modulo $m_0$, since $p_k$ must be a multiple of $f$.
The difficulty with $\sigma$ comes when we pass from residues to integers.
It is here that we will use the equality~\eqref{relation} to reduce the
loss from $\sigma^3$ to $\sigma^2$.

Given $p_k$, \eqref{divide} determines $m_im_j$
only modulo $m_0/f$, as
\[
 m_im_j\equiv s\,\frac{p_k}{f}\,
       \left(\frac{A_{ij}}f\right)^{-1}\pmod{m_0/f}.
\]
Here $f\mid p_k$ since $(s,m_0)=1$, and $m_0/f>1$ since
$m\nmid\alpha_i-\alpha_j$. Thus we have at most $f$ possibilities for
$m_im_j$ modulo $m_0$. We gain back the same factor $f$ in counting the
$p_k$'s. Indeed, $0<|p_k|<2W$ and $f\mid p_k$ leave us with $O(W/f)$
choices, none if $f\ge2W$. Thus
\[
 \#\{(p_k,m_im_j\bmod m_0)\}\lesssim (W/f)f=W.
\]
Applying this three times gives $O(W^3)$ choices for $\vp$ and the
three products $r_{ij}={m_im_j\bmod m_0}$ taken together.

We can now argue as in the case of a prime. We have
\[
 m_1^2\equiv r_{12}r_{31}r_{23}^{-1}\pmod{m_0}.
\]
A unit has at most $4\cdot 2^{\omega(m_0)}\le4\tau(m_0)$ square roots
modulo $m_0$, where $\omega$ counts distinct prime factors. Indeed, two
square roots $y,z$ of the same unit modulo $p^a$ satisfy
$p^a\mid(y-z)(y+z)$. For odd $p$ at most one factor is divisible by $p$, giving
$y\equiv\pm z\pmod{p^a}$.
For $p=2$, $a\ge2$, at least one factor is not divisible by $4$, so
$y\equiv\pm z\pmod{2^{a-1}}$, giving at most four roots. The Chinese remainder
theorem gives the assertion. Having chosen $m_1$ modulo $m_0$, we find
$m_2,m_3$ by dividing $r_{12},r_{31}$ by $m_1$. Thus, with $s$ fixed, the
number of possibilities for $\vp$ and $\vm\bmod m_0$ is $\laa W^3$.

At first sight we seem to lose a factor of $\sigma^3$ in passing from
residues to integers. Indeed, an interval of length $O(m)=O(\sigma m_0)$
contains $O(\sigma)$ integers in a given residue class modulo $m_0$.
We only lose $\sigma^2$ since, once we pick $m_1,m_2$, we have by~\eqref{relation}
\[
 m_3=-\frac{p_1m_1+p_2m_2}{p_3}.
\]
Recall that $p_3\ne0$. Finally $\sigma sW=cW\lesssim J/d^2$, by~\eqref{hsize}.
Summing over the $O(J/(d^2\sigma W))$ choices of the
positive integer $s$ we get, using also $\sigma W\lesssim J/d^2$,
\[
 |\cD_W|\laa W^3\sigma^2\,\frac{J}{d^2\sigma W}
 =\frac{J}{d^2}\,\sigma W^2\lesssim\left(\frac{J}{d^2}\right)^2W.\qedhere
\]
\end{proof}

\subsection{Counting the \texorpdfstring{$x$}{x}'s}\label{spatial}

\begin{proposition}\label{coords}
For every $(\vp,\vm)\in\cD_W$ we have
\[
 Z(\vp,\vm)\lesssim\frac{U^2N}{2^{2l}W}.
\]
\end{proposition}
\begin{proof}
Fix $(\vp,\vm)\in\cD_W$. Since $x$ determines $v=(x,t)$, it suffices
to count the $x$'s. Multiplying the inequality for the $x$'s in~\eqref{edge} by
$q_i=dm_i$ we get rid of the $b_i$'s, and are left with
\begin{equation}\label{space}
 \|dm_i(x-x_i)\|\le U/2^l,\qquad i=1,2,3.
\end{equation}
If $\|x-y\|\le1/(4N)$ we have
\[
 \|dm_i(y-x_i)\|\le U/2^l+q_i/(4N)\le U/2^l+Q/N.
\]
The intervals of radius $1/(4N)$ centered at the $x$'s have bounded
overlap, by separation. Thus, using the same $F_H$ as in~\eqref{Fej},
\begin{align}
 Z(\vp,\vm)&\lesssim N\int_\T\prod_{i=1}^3 F_H\big(dm_i(y-x_i)\big)\,dy\notag\\
 &\lesssim \frac{N}{H^3}
 \#\{\vk\in\Z^3:|\vk|_\infty<H,\ \vk\cdot\vm=0\}.\label{fourcount}
\end{align}
Indeed, upon expanding the product we integrate
\[
 e\big(dy(k_1m_1+k_2m_2+k_3m_3)\big)\,
 e\big(-d(k_1m_1x_1+k_2m_2x_2+k_3m_3x_3)\big)
\]
in $y$. This gives zero unless $k_1m_1+k_2m_2+k_3m_3=0$. We then
take absolute values and use the bound $H^{-3}$ for the product of
the three Fourier coefficients.

To count the solutions of this last equation we go back
to the $t$'s. By~\eqref{relation}, $\vp$ solves~$\vk\cdot\vm=0$.
We claim that \emph{every} solution with
$|\vk|_\infty<H$ is an integral multiple of $\vp$.

Indeed, pick any one of the vertices $v_*=(x_*,t_*)$ giving rise to
$(\vp,\vm)$ and let $\vu$ be the corresponding vector in~\eqref{u}.
Since $\vk\cdot\vm=0$ we have
\[
 |\vk\cdot\vu|=|\vk\cdot(\vu-(qt_*-\theta)\vm)|
 \lesssim\frac{HQ}{d2^lN}\lesssim\frac{Q}{dN}
 \lesssim\frac1{d2^l}.
\]
The left hand side is an integer, while $2^l\ge N^{1/4}$ by~\eqref{scales}.
Thus $\vk\cdot\vu=0$. Note that $\vu$ may depend on the choice of
$v_*$. The set of $\vk$'s in~\eqref{fourcount} depends only on $\vm$.

Since $\vu\times\vm=c\vp\ne0$, it follows that $\vk=\rho\vp$ with
$\rho\in\mathbb R$. As $\vp$ is primitive there are integers $s_i$
with $\sum s_ip_i=1$, thus $\rho=\sum s_ik_i\in\Z$.
Conversely $\vk\cdot\vm=0$ for every $\vk\in\Z\vp$, by~\eqref{relation}.
We are left with at most $1+2H/W$ choices for $\vk$. Note that
\[
 \frac WH\lesssim\frac{UJ}{2^l}\lesssim\frac{UN}{2^{4l}}\le 1
\]
by~\eqref{scales}. Thus $1+2H/W\lesssim H/W$. Substitution in~\eqref{fourcount}
gives
\[
 Z(\vp,\vm)\lesssim \frac{N}{H^3}\,\frac{H}{W}
 \lesssim \frac{U^2N}{2^{2l}W}.\qedhere
\]
\end{proof}

\begin{samepage}
\begin{proof}[Proof of Theorem~\ref{main}]
In the case~\eqref{assumefew} we proved~\eqref{few} in
Proposition~\ref{fewprop}. In the remaining case, by Propositions~\ref{pairs}
and~\ref{coords}, for each dyadic $W$ we have
\[
 \sum_{(\vp,\vm)\in\cD_W} Z(\vp,\vm)
 \laa \left(\frac{J}{d^2}\right)^2 W\,
 \frac{U^2N}{2^{2l}W}
 =\frac{U^2N}{2^{2l}}\,\left(\frac{J}{d^2}\right)^2.
\]
Each joint neighbor contributes to exactly one of these sums, by
uniqueness in~\eqref{edge}. Since $1\le W\lesssim J/d^2\lesssim N$ whenever
the sum is nonzero, summing in~$W$ proves~\eqref{strongZ}. Together with
Lemma~\ref{popular} this proves~\eqref{many}. We have seen in Section~2 that
either~\eqref{few} or~\eqref{many} implies~\eqref{width}. Taking $U=1$ and
$M\ge N^{1/14}$ gives~\eqref{goal}.
\end{proof}
\end{samepage}

\begin{remark}
Let us make a final comment  on the relevance of use of three vertices. In Proposition~\ref{pairs} we would like to have at
least three. Take $m$ to be a prime. Prescribing a nonzero value for
$m_1m_2$ modulo $m$ leaves us with $m-1$ choices for the pair of residues.
Prescribing all three nonzero products determines $m_1^2$ modulo $m$,
thus leaving us with at most two choices for the triple of residues.

In Proposition~\ref{coords} we would like to have at most three. Since
$\vu$ and $\vm$ are linearly independent, the two equations
$\vk\cdot\vu=\vk\cdot\vm=0$ force all the $\vk$'s counted in~\eqref{fourcount}
to lie on the line $\mathbb R\vp$. With four vertices
these two equations alone would leave us with a plane.
\end{remark}

\begin{samepage}

\end{samepage}
\end{document}